\documentclass[12pt,reqno]{amsart}
\usepackage{amsmath,amssymb,amsthm,mathtools,mathrsfs}
\usepackage[margin=1.15in]{geometry}
\usepackage[T1]{fontenc}
\usepackage{hyperref}
\hypersetup{colorlinks=true,linkcolor=blue,citecolor=blue,urlcolor=blue}
\numberwithin{equation}{section}
\newtheorem{theorem}{Theorem}[section]
\newtheorem{lemma}[theorem]{Lemma}
\newtheorem{corollary}[theorem]{Corollary}
\newtheorem{proposition}[theorem]{Proposition}
\usepackage{pgfplots, tikz}
\pgfplotsset{compat=1.18}
\newtheorem{remark}[theorem]{Remark}
\newcommand{\D}{\mathbb D}
\newcommand{\C}{\mathbb C}
\newcommand{\A}{\mathcal A}
\newcommand{\Pc}{\mathcal P}
\newcommand{\Jc}{\mathcal J}
\newcommand{\Uc}{\mathrm{UCV}}
\newcommand{\St}{\mathcal S^*}
\newcommand{\Om}{\Omega_{\mathrm p}}

\DeclareMathOperator{\Rea}{Re}

\title[Convexity radii for a two-parameter close-to-convex family]{Convexity radii for a two-parameter close-to-convex family}
\author{Lakshmipriya Arul and Vaithiyanathan Ravichandran}
\address{Department of Mathematics, National Institute of Technology Tiruchirappalli, India-620015.}
\date{}
\begin{document}
\begin{abstract}
For $0\le\alpha,\beta<1$, let $\Jc(\alpha,\beta)$ denote the class of normalized analytic functions $f$ for which $zf'(z)=g(z)p(z)$ with $g$ starlike of order $\alpha$ and $\Rea p>\beta$. We determine the exact variability region of $1+zf''(z)/f'(z)$ on a circle $|z|=r$, by using the full Dieudonn\'e disk rather than a separate modulus estimate for $zp'(z)/p(z)$. An explicit three-real-variable minimization then characterizes the sharp radius of uniform convexity for every pair $(\alpha,\beta)$. We obtain sharp formulas for $\beta=0$ and for $\beta=1/2$ with $0\le\alpha\le1/2$, identify the extremals, and calculate the limiting radius as $\beta\uparrow1$. We extend the method to general Ma–Minda convexity domains and obtain a sharp formula based on the distance to the complement of the domain, valid for all parameter values.  Explicit sharp radii are derived for Janowski convexity and for exponential, lemniscate, cardioid and nephroid targets; additional formulas are obtained for $\beta=1/2$ in specified ranges. 
\end{abstract}
\maketitle

\section{Introduction}
Let $\A$ denote the class of functions $f(z)=z+\sum_{n=2}^{\infty}a_nz^n$ analytic in $\D=\{z\in\C:|z|<1\}$. For $0\le\alpha<1$, let $\St(\alpha)$ denote the normalized starlike functions of order $\alpha$, characterized by
\begin{equation*}
	\Rea\frac{zg'(z)}{g(z)}>\alpha\qquad(z\in\D).
\end{equation*}
For \( 0\le\beta<1, \) we consider the class of Carath\'eodory function of order \(\beta\) defined by 
\( 
\Pc(\beta)=\bigl\{p:p\text{ analytic in }\D,\ p(0)=1,\ \Rea p(z)>\beta\bigr\}.
\)
Following the notation of \cite{MR1371463,MR0160890}, define $\Jc(\alpha,\beta)$ to consist of functions $f\in\A$ for which there is $g\in\St(\alpha)$ such that
\begin{equation*}
	\Rea\frac{zf'(z)}{g(z)}>\beta \qquad(z\in\D).
\end{equation*}
Equivalently, $zf'=g p$ for some $g\in\St(\alpha)$ and $p\in\Pc(\beta)$. In particular, the functions in $\Jc(\alpha,\beta)$ are close-to-convex \cite{MR0054711} and hence univalent.

The class of uniformly convex functions \(\Uc\) introduced by Goodman has the analytic characterization \cite{MR1145573,MaMinda1992,MR1128729}: a function \(f\) belongs to \(\Uc\) if and only if
\begin{equation}  \label{p3eq:ucv}
	1+\frac{zf''(z)}{f'(z)}\in\Om \qquad (z\in\mathbb{D}),
\end{equation}
where
\(
\Om=\{w:|w-1|<\operatorname{Re}w\}.
\)
This domain is the region to the right of the parabola \((\operatorname{Im}w)^2=2\operatorname{Re}w-1\), whose leftmost point is \(1/2\).

Theorem 2.3 of \cite{MR1371463} gives a radius of uniform convexity for the class $\Jc(\alpha,\beta)$ and claims the sharp special value $3-2\sqrt2$ for $\Jc(1/2,0)$.  We provide a function that violates the claimed second-branch radius. The sharp value $3-2\sqrt2$ remains true, although the extremal printed in that paper is not normalized.  We record precisely why the general radius assertion in \cite[Theorem~2.3]{MR1371463} requires correction. The paper uses the estimate
\begin{equation*}
	\left|\frac{zp'(z)}{p(z)}\right|\le\frac{2(1-\beta)r}{1-r^2},\qquad |z|=r,\ p\in\Pc(\beta).
\end{equation*}
It is not valid for general $\beta>0$. For instance, take $\beta=1/2$ and $p(z)=1/(1-z)$. At a positive real point $z=r$,
\[
\left|\frac{rp'(r)}{p(r)}\right|=\frac r{1-r}>\frac r{1-r^2}.
\]

Our method keeps the full dependence on $t=\omega(z)$ in the
Schwarz-function representation of $p$. For each fixed $t$, we
obtain an exact disk containing the possible values of the
derivative term. However, the union of these disks over
$|t|\leq r$ is generally not a single disk. Since the starlike
and Carath\'eodory functions can be chosen independently, this
gives the exact variability region of
$1+zf''(z)/f'(z)$. Hence, we obtain a sharp characterization
of the radius for all parameter values. We also derive explicit
formulas and identify extremal functions in several special
cases. Further, we extend the method to Ma--Minda
convexity domains and obtain sharp radii for Janowski,
exponential, lemniscate, cardioid, and nephroid domains using
the geometry of the largest disks contained in these domains.

\section{An exact derivative variability disk}
We begin with a precise form of the Dieudonn\'e lemma. Throughout this paper, $\mathbb{D}(c,\rho)$ denotes the open
disk $\{w\in\mathbb{C}:|w-c|<\rho\}$, while
$\overline{\mathbb{D}}(c,\rho)$ denotes the closed disk
$\{w\in\mathbb{C}:|w-c|\leq\rho\}$.

\begin{lemma}[Dieudonn\'e's lemma] \label{p3dieulemma}
	Let $\omega:\D\to\D$ be analytic with $\omega(0)=0$. For a fixed  $z_0\in\D\setminus\{0\}$ such that $r=|z_0|$, let $\omega(z_0)=t$ with $|t|\le r$. Then the variability set of $z_0\omega'(z_0)$ is
	\begin{equation*}
		\left\{t+\xi:|\xi|\le\frac{r^2-|t|^2}{1-r^2}\right\}.
	\end{equation*}
	For $|t|<r$, every boundary point is attained by a finite Blaschke product of degree two. If $|t|=r$, the set is the singleton $\{t\}$.
\end{lemma}


We first obtain the variability disk of
$zp'(z)/p(z)$ by applying Dieudonn\'e's lemma to the
Schwarz-function representation of $p$. Recall that, for every $p\in\Pc(\beta)$, there exists a Schwarz
function $\omega$ with $\omega(0)=0$ such that
\[
p(z)=\frac{1+(1-2\beta)\omega(z)}{1-\omega(z)}.
\]
This representation follows from the standard correspondence
between functions with positive real part and Schwarz functions.\cite{https://doi.org/10.1007/978-981-95-8816-9}

\begin{lemma} \label{p3carathlemma}
	Let $0\le\beta<1$, $|z_0|=r\in(0,1)$, and $p\in\Pc(\beta)$. Write
	\begin{equation} \label{p3eq:omega-rep}
		p(z)=\frac{1+(1-2\beta)\omega(z)}{1-\omega(z)},\qquad
		\omega(0)=0,\quad |\omega(z)|<1,
	\end{equation}
	and let $\omega(z_0)=t$, $|t|\le r$. Define
	\begin{align*}
		V_\beta(t)&=\frac{2(1-\beta)t}{(1-t)(1+(1-2\beta)t)},\\
		E_\beta(r,t)&=\frac{2(1-\beta)(r^2-|t|^2)}{(1-r^2)|1-t|\,|1+(1-2\beta)t|}.
	\end{align*}
	Then the exact variability set of $z_0p'(z_0)/p(z_0)$ is
	\(
	\overline{D}\bigl(V_\beta(t),E_\beta(r,t)\bigr).
	\)
	Each point is attained by some $p\in\Pc(\beta)$, and every boundary point is realized by a Schwarz function that is a Blaschke product of degree at most two.
\end{lemma}

\begin{proof}
	Direct differentiation of \eqref{p3eq:omega-rep} gives
	\begin{equation}\label{p3eq:logp}
		\frac{zp'(z)}{p(z)}
		=\frac{2(1-\beta)z\omega'(z)}{(1-\omega(z))(1+(1-2\beta)\omega(z))}.
	\end{equation}
	\noindent
	With $\omega(z_0)=t$, Lemma~\ref{p3dieulemma} says $z_0\omega'(z_0)=t+\xi$, $|\xi|\le(r^2-|t|^2)/(1-r^2)$. The map from $\xi$ to \eqref{p3eq:logp} at $z_0$ is multiplication by a fixed nonzero complex number, so its image is exactly the disk \(\overline{D}\bigl(V_\beta(t),E_\beta(r,t)\bigr)\). Attainment follows from the Blaschke product of degree at most obtained from Lemma \ref{p3dieulemma}.
\end{proof}

For $g\in\St(\alpha)$, the function
$zg'(z)/g(z)$ belongs to $\Pc(\alpha)$. By the
sharp disk estimate for functions in $\Pc(\alpha)$,
we obtain the following exact variability result.

\begin{lemma} \label{p3starlikedisklemma}
	For $0\le\alpha<1$ and $|z_0|=r\in(0,1)$, the variability region of $z_0g'(z_0)/g(z_0)$ over $g\in\St(\alpha)$ is the closed disk
	\( 
	\overline{D}\bigl(a_\alpha(r),d_\alpha(r)\bigr),\) \text{ where }
	\begin{equation*}
		a_\alpha(r)=\frac{1+(1-2\alpha)r^2}{1-r^2},\quad
		d_\alpha(r)=\frac{2(1-\alpha)r}{1-r^2}.
	\end{equation*}
	Every point is attained, and boundary values are realized by
	\begin{equation}\label{p3eq:phiext}
		g_\varepsilon(z)=\frac{z}{(1-\varepsilon z)^{2(1-\alpha)}},\qquad|\varepsilon|=1.
	\end{equation}
\end{lemma}

We now combine the variability results obtained for the
starlike and Carath\'eodory factors to determine the exact
variability region of $W_f(z_0)$. Since
\[
zf'(z)=g(z)p(z),
\]
where $g\in\St(\alpha)$ and $p\in\Pc(\beta)$, logarithmic
differentiation gives
\begin{equation} \label{p3Weqn}
	\mathcal W_{f}(z)=1+\frac{zf''(z)}{f'(z)}
	=
	\frac{zg'(z)}{g(z)}+\frac{zp'(z)}{p(z)}.
\end{equation}
The following proposition gives the exact set of possible
values of this expression on $|z|=r$.

\begin{proposition} \label{p3unionlem}
	Let $f$ vary over $\Jc(\alpha,\beta)$ and fix $|z_0|=r\in(0,1)$. Then the exact set of values of
	$W_f(z_0)=1+z_0f''(z_0)/f'(z_0)$ is
	\begin{equation}\label{p3eq:exactunion}
		\mathcal W_{\alpha,\beta}(r)=
		\bigcup_{|t|\le r}
		\overline{D}\left(a_\alpha(r)+V_\beta(t),\ d_\alpha(r)+E_\beta(r,t)\right).
	\end{equation}
	Every point in the union is realized by a function from $\Jc(\alpha,\beta)$.
\end{proposition}

\begin{proof}
	From \eqref{p3Weqn}, we have
	\[
	W_f(z_0)=
	\frac{z_0g'(z_0)}{g(z_0)}
	+
	\frac{z_0p'(z_0)}{p(z_0)}.
	\]
	For a fixed $t=\omega(z_0)$, Lemmas~\ref{p3carathlemma}
	and \ref{p3starlikedisklemma} show that the two terms on
	the right-hand side vary independently over the closed
	disks
	\(
	\overline{D}\bigl(a_\alpha(r),d_\alpha(r)\bigr)
	\) and \(
	\overline{D}\bigl(V_\beta(t),E_\beta(r,t)\bigr),
	\)
	respectively. Since the factors $g$ and $p$ can be chosen
	independently, the set of possible values of their sum is
	the Minkowski sum of these two disks. Using the fact that
	the Minkowski sum of two closed disks is a closed disk
	whose centre and radius are the sums of the respective
	centres and radii, we obtain
	\[
	\overline{D}\left(
	a_\alpha(r)+V_\beta(t),
	d_\alpha(r)+E_\beta(r,t)
	\right).
	\]
	Finally, taking the union over all $t$ with $|t|\leq r$
	gives \eqref{p3eq:exactunion}. The attainment of every
	point follows from
	Lemmas~\ref{p3carathlemma} and \ref{p3starlikedisklemma}.
\end{proof}

\section{The sharp radius theorem for Uniform Convexity}

To determine the sharp radius of uniform
convexity for the class $\Jc(\alpha,\beta)$, we first describe
the parabolic region in terms of its tangent lines. This
description allows us to obtain a simple condition for a disk
to be contained in $\Om$. For $s\in\mathbb R$, define
\[
L_s(w)=\Rea[(1+is)w]-\frac{1-s^2}{2}.
\]
Writing $w=x+iy$, we obtain
\begin{equation*}
	L_s(w)
	=x-\frac{1+y^2}{2}+\frac{(s-y)^2}{2}.
\end{equation*}
It follows that
\begin{equation*}
	\Om=\bigcap_{s\in\mathbb R}
	\{w\in\mathbb C:L_s(w)>0\}.
\end{equation*}
Thus, the lines $L_s(w)=0$ are the tangent lines to the
parabola at the points
\[
\frac{1+s^2}{2}+is,\qquad s\in\mathbb R.
\]

\begin{lemma}  \label{p3lem:support}
	A closed disk $\overline{D}(c,\rho)$ is contained in
	$\overline{\Om}$ if and only if
	\begin{equation}\label{p3eq:disk-test}
		\Rea[(1+is)c]-\rho\sqrt{1+s^2}
		-\frac{1-s^2}{2}\geq0
		\qquad(s\in\mathbb R).
	\end{equation}
	Moreover, the closed disks are contained in \(\Om\) if we have strict inequalities for all $s\in\mathbb R.$
\end{lemma}

\begin{proof}
	For any $s\in\mathbb R$, we have
	\[
	\min_{|w-c|\leq\rho}\Rea[(1+is)w]
	=
	\Rea[(1+is)c]-\rho\sqrt{1+s^2}.
	\]
	Therefore, the disk $\overline{D}(c,\rho)$ is contained
	in $\overline{\Om}$ if and only if
	\[
	\min_{|w-c|\leq\rho}L_s(w)\geq0
	\qquad(s\in\mathbb R),
	\]
	which gives \eqref{p3eq:disk-test}. Since the left-hand side of \eqref{p3eq:disk-test} is a continuous
	function of $s$ and tends to $+\infty$ as $|s|\to\infty$,
	it attains its minimum at some finite value of $s=s_0$.
	Consequently, if the minimum is positive at \(s=s_0,\) it is positive for every $s\in\mathbb R$. Thus, the inequalities are
	strict if and only if the closed disk is contained in $\Om$.
\end{proof}

For $0<r<1$, $|t|\leq r$, and $s\in\mathbb R$, define
\begin{align}\label{p3eq:H}
	H_{\alpha,\beta}(r,t,s)
	={}&a_\alpha(r)+\Rea\bigl[(1+is)V_\beta(t)\bigr]
	-\sqrt{1+s^2}\,\bigl(d_\alpha(r)+E_\beta(r,t)\bigr)
	-\frac{1-s^2}{2}.
\end{align}
We now define
\begin{equation}\label{p3eq:M}
	M_{\alpha,\beta}(r)
	=\min_{\substack{|t|\leq r\\s\in\mathbb R}}
	H_{\alpha,\beta}(r,t,s),
	\qquad
	M_{\alpha,\beta}(0)=\frac12.
\end{equation}
Here, the minimization is taken over the complex variable
$t$ (with $|t|\leq r$) and the real variable $s$.  The function $M_{\alpha,\beta}(r)$ gives the minimum value
of the parabolic disk condition over all possible values of
$t$ and $s$. Thus, its sign determines whether all the disks
in the exact variability region are contained in the
parabolic region. We use this function to obtain the sharp
radius of uniform convexity.

\begin{theorem}\label{p3mainthm}
	Let $0\leq\alpha,\beta<1$. The function
	$M_{\alpha,\beta}$ is continuous on $[0,1)$,
	with $M_{\alpha,\beta}(0)>0$ and
	$M_{\alpha,\beta}(r)<0$ for some $r\in(0,1)$.
	Then the radius
	\begin{equation*}
		R_{\alpha,\beta}
		=\min\{r\in(0,1):M_{\alpha,\beta}(r)=0\}
	\end{equation*}
	is well defined and is the sharp uniform convexity radius
	of the class $\Jc(\alpha,\beta)$. Moreover, every function
	$f\in\Jc(\alpha,\beta)$ is uniformly convex in
	$|z|<R_{\alpha,\beta}$, and the radius is attained by
	an extremal function whose starlike factor is of the form
	\eqref{p3eq:phiext} and whose Carath\'eodory factor is
	generated by a Blaschke product of degree at most two.
\end{theorem}

\begin{proof}
	For any fixed $r_1<1$, the functions
	$a_\alpha(r)$ and $d_\alpha(r)$ are bounded for
	$0\leq r\leq r_1$. Also, $V_\beta(t)$ and
	$E_\beta(r,t)$ are continuous and bounded for
	$0\leq r\leq r_1$ and $|t|\leq r$. Their denominators
	do not vanish in this range. Moreover, the term
	$s^2/2$ in \eqref{p3eq:H} dominates the remaining terms
	as $|s|\to\infty$, uniformly for these values of $r$
	and $t$. Hence, the minimization over $s\in\mathbb R$
	can be restricted to a sufficiently large bounded
	interval, uniformly for $r\in[0,r_1]$. Consequently,
	the minimum in \eqref{p3eq:M} is attained.
	
	To establish continuity, write $t=ru$, where $|u|\leq1$.
	The minimization is then taken over a fixed compact set
	in $(u,s)$, and the function being minimized is
	continuous in all its variables. By the continuity
	theorem for minima of continuous functions over compact
	sets, $M_{\alpha,\beta}(r)$ is continuous on $[0,r_1]$.
	Since $r_1<1$ is arbitrary, $M_{\alpha,\beta}$ is
	continuous on $[0,1)$. In particular, at $r=0$,
	\[
	M_{\alpha,\beta}(0)
	=\min_{s\in\mathbb R}\frac{1+s^2}{2}
	=\frac12.
	\]
	\noindent
	Next, we show that $M_{\alpha,\beta}(r)$ is negative
	for some $r\in(0,1)$. Taking $t=s=0$ in
	\eqref{p3eq:H}, we obtain
	\[
	V_\beta(0)=0,\qquad
	E_\beta(r,0)=\frac{2(1-\beta)r^2}{1-r^2},
	\]
	and hence
	\[
	M_{\alpha,\beta}(r)
	\leq
	a_\alpha(r)-d_\alpha(r)
	-\frac{2(1-\beta)r^2}{1-r^2}
	-\frac12.
	\]
	A direct calculation gives
	\[
	a_\alpha(r)-d_\alpha(r)
	=
	\alpha+(1-\alpha)\frac{1-r}{1+r},
	\]
	which remains bounded as $r\to1^-$. On the other hand,
	\[
	\frac{2(1-\beta)r^2}{1-r^2}
	\longrightarrow+\infty
	\qquad\text{as }r\to1^-,
	\]
	since $\beta<1$. Therefore, the upper bound for
	$M_{\alpha,\beta}(r)$ tends to $-\infty$, and
	$M_{\alpha,\beta}(r)<0$ for some $r\in(0,1)$.
	
	Since $M_{\alpha,\beta}(0)=1/2>0$ and
	$M_{\alpha,\beta}$ is continuous, it has a first
	positive zero. We denote this zero by
	$R_{\alpha,\beta}$.
	
	For $0<r<R_{\alpha,\beta}$, by the definition of the
	first zero and the continuity of $M_{\alpha,\beta}$, 
	we have
	\(
	M_{\alpha,\beta}(r)>0.
	\)
	Thus,
	\[
	H_{\alpha,\beta}(r,t,s)>0
	\qquad
	\text{for all } |t|\leq r,\quad s\in\mathbb R.
	\]
	By Lemma~\ref{p3lem:support}, each disk in the exact
	variability region \eqref{p3eq:exactunion} is therefore
	contained in $\Om$. Hence, Proposition~\ref{p3unionlem}
	gives
	\(
	W_f(z)\in\Om
	\text{ for every } |z|=r\)
	and \(f\in\Jc(\alpha,\beta).
	\)
	Since this holds for every $r<R_{\alpha,\beta}$,
	the analytic characterization \eqref{p3eq:ucv} shows
	that every function in $\Jc(\alpha,\beta)$ is uniformly
	convex in $|z|<R_{\alpha,\beta}$.
	
	For sharpness, since
	the minimum in \eqref{p3eq:M} is attained, there exist
	$t_0$, with $|t_0|\leq R_{\alpha,\beta}$, and
	$s_0\in\mathbb R$ such that
	\begin{equation} \label{p3minsharp}
		H_{\alpha,\beta}(R_{\alpha,\beta},t_0,s_0)=0.
	\end{equation}
	For simplicity, write $R=R_{\alpha,\beta}$ and set
	\[
	c_0=a_\alpha(R)+V_\beta(t_0),\qquad
	\rho_0=d_\alpha(R)+E_\beta(R,t_0).
	\]
	The corresponding disk in \eqref{p3eq:exactunion} is
	$\overline{D}(c_0,\rho_0)$.
	By the definition of $H_{\alpha,\beta}$, equation \eqref{p3minsharp} gives
	\[
	\Re[(1+is_0)c_0]
	-\rho_0\sqrt{1+s_0^2}
	-\frac{1-s_0^2}{2}=0.
	\]
	The point of $\overline{D}(c_0,\rho_0)$ at which
	$\Re[(1+is_0)w]$ attains its minimum is
	\begin{equation*} 
		w_0=c_0-\rho_0
		\frac{1-is_0}{\sqrt{1+s_0^2}}.
	\end{equation*}
	Consequently,
	\(
	L_{s_0}(w_0)=0.
	\)	Moreover, since $M_{\alpha,\beta}(R)=0$, we have
	\[
	H_{\alpha,\beta}(R,t,s)\geq0
	\qquad
	\text{for all } |t|\leq R,\quad s\in\mathbb R.
	\]
	By Lemma~\ref{p3lem:support}, the disk
	$\overline{D}(c_0,\rho_0)$ is contained in
	$\overline{\Om}$. Thus, $w_0\in\overline{\Om}$.
	Since $L_{s_0}(w_0)=0$, the point $w_0$ lies on
	$\partial\Om$.  By the exact variability result in
	Proposition~\ref{p3unionlem}, there exists
	$f_0\in\Jc(\alpha,\beta)$ such that
	\(
	W_{f_0}(R)=w_0\in\partial\Om.
	\)
	Therefore, $f_0$ is not uniformly convex in any
	disk of radius greater than $R$. This proves that
	$R_{\alpha,\beta}$ is the best possible radius.
\end{proof}

The preceding theorem establishes the sharpness of the uniform convexity radius. We now give an explicit construction of an extremal function that attains the boundary of the parabolic region at the sharp radius.

\begin{proposition}
	Let $r=R_{\alpha,\beta}$ and let $(t,s)$ attain the minimum in \eqref{p3eq:M}. Define
	\[
	q=a_\alpha(r)-d_\alpha(r)\frac{1-is}{\sqrt{1+s^2}},\qquad
	\varepsilon=\frac{q-1}{r(q+1-2\alpha)}.
	\]
	Then $|\varepsilon|=1$. Set
	\begin{equation}\label{p3eq:extp}
		\begin{aligned}
			g(z)&=\frac{z}{(1-\varepsilon z)^{2(1-\alpha)}},\\
			D&=(1-t)(1+(1-2\beta)t),\qquad
			\lambda=-\frac{1-is}{\sqrt{1+s^2}}\frac{D}{|D|},\\
			\omega(z)&=z\frac{t/r+\lambda(z-r)/(1-rz)}{1+(\overline{t}/r)\lambda(z-r)/(1-rz)},\\
			p(z)&=\frac{1+(1-2\beta)\omega(z)}{1-\omega(z)},\\
			f(z)&=\int_0^z\frac{g(\zeta)p(\zeta)}{\zeta}\,d\zeta.
		\end{aligned}
	\end{equation}
	Then $f\in\Jc(\alpha,\beta)$ and $1+rf''(r)/f'(r)\in\partial\Om$.
\end{proposition}

\begin{proof}
	Let \( 
	u=(1-is)/\sqrt{1+s^2}.
	\)
	Then we have $|u|=1$ and 
	\(
	q=a_\alpha(r)-d_\alpha(r)u.
	\)
	Since $q$ lies on the boundary of the disk
	$\overline D(a_\alpha(r),d_\alpha(r))$, a direct
	calculation gives
	\[
	|q-1|^2=r^2|q+1-2\alpha|^2.
	\]
	Thus, $|\varepsilon|=1$. Differentiating \(g\) from \eqref{p3eq:extp}, we get 
	\[
	\frac{zg'(z)}{g(z)}
	=\frac{1+(1-2\alpha)\varepsilon z}
	{1-\varepsilon z}.
	\]
	Hence \(g \in \mathcal{S}^*(\alpha)\) and by the choice of $\varepsilon$, we obtain
	\[
	\frac{rg'(r)}{g(r)}=q
	=a_\alpha(r)-d_\alpha(r)u.
	\]
	By the definition of \(u,\) we have 
	\(
	\lambda=-uD/|D|
	\) and hence $|\lambda|=1$. 
	Since $|t|\leq r$, the function \(\omega\)  as defined in \eqref{p3eq:extp} is analytic in
	$\mathbb D$, satisfies $\omega(0)=0$, and
	$|\omega(z)|<1$ for $z\in\mathbb D$. Therefore, $\omega$ is a Schwarz function. Moreover,
	\(
	\omega(r)=t.
	\)
	Differentiating \(\omega\) at \(r,\) we get 
	\[
	r\omega'(r)
	=t+\frac{r^2-|t|^2}{1-r^2}\lambda.
	\]
	Now, for this \(\omega\) from the definition of \(p\) in \eqref{p3eq:extp}, we have
	$p\in\Pc(\beta)$. Differentiating \(p\), we get
	\[
	\frac{zp'(z)}{p(z)}
	=
	\frac{2(1-\beta)z\omega'(z)}
	{(1-\omega(z))(1+(1-2\beta)\omega(z))}.
	\]
	Evaluating at $z=r$ and using $\omega(r)=t$, we obtain
	\[
	\frac{rp'(r)}{p(r)}
	=
	\frac{2(1-\beta)}{D}
	\left(t+\frac{r^2-|t|^2}{1-r^2}\lambda\right).
	\]
	By the definition of $V_\beta$, $E_\beta$ and
	$\lambda$, this becomes
	\[
	\frac{rp'(r)}{p(r)}
	=V_\beta(t)-E_\beta(r,t)u.
	\]
	Finally, by the definition of \(f\) in \eqref{p3eq:extp}, and since $g\in\St(\alpha)$ and $p\in\Pc(\beta)$,
	the function $f$ belongs to $\Jc(\alpha,\beta)$.
	Using $zf'(z)=g(z)p(z)$, we obtain
	\[
	\begin{aligned}
		1+\frac{rf''(r)}{f'(r)}
		&=\frac{rg'(r)}{g(r)}
		+\frac{rp'(r)}{p(r)}=a_\alpha(r)+V_\beta(t)
		-\bigl(d_\alpha(r)+E_\beta(r,t)\bigr)u.
	\end{aligned}
	\]
	Denote this value by $w_0$. Since
	$H_{\alpha,\beta}(r,t,s)=0$, we have
	\(
	L_s(w_0)=0.
	\)
	Furthermore, theorem~\ref{p3mainthm} and Lemma~\ref{p3lem:support} show that the corresponding variability disk
	is contained in $\overline{\Om}$. Hence,
	$w_0\in\overline{\Om}$. Since $L_s(w_0)=0$, it follows
	that $w_0\in\partial\Om$.  Therefore,
	\[
	1+\frac{rf''(r)}{f'(r)}\in\partial\Om,
	\]
	which proves the assertion.
\end{proof}


\begin{theorem}[\(\beta=0\)] \label{p3beta0}
	For every $0\le\alpha<1$,
	\begin{equation}\label{p3eq:Rbeta0}
		R_{\alpha,0}=\frac{1}{2(2-\alpha)+\sqrt{4\alpha^2-12\alpha+13}}.
	\end{equation}
	Equivalently, $R_{\alpha,0}$ is the smallest positive root of
	\begin{equation}\label{p3eq:quadbeta0}
		1-4(2-\alpha)r+(3-4\alpha)r^2=0.
	\end{equation}
	The radius is sharp for the normalized function
	\begin{equation}\label{p3eq:falpha0}
		f_{\alpha,0}(z)=\int_0^z\frac{1-\zeta}{(1+\zeta)^{3-2\alpha}}\,d\zeta.
	\end{equation}
\end{theorem}

\begin{proof}
	For $p\in\Pc(0)$ write $p=(1+\omega)/(1-\omega)$, where $\omega$ is a Schwarz function. By Schwarz--Pick and Schwarz's lemma, for $|z|=r$,
	\[
	\left|\frac{zp'(z)}{p(z)}\right|
	=\frac{2|z\omega'(z)|}{|1-\omega(z)^2|}
	\le\frac{2r(1-|\omega(z)|^2)}{(1-r^2)(1-|\omega(z)|^2)}
	=\frac{2r}{1-r^2}.
	\]
	By Lemma~\ref{p3starlikedisklemma} and \eqref{p3Weqn}, $W_f(z)$ belongs to
	\begin{equation}\label{p3eq:disk0}
		\overline D\left(a_\alpha(r),\frac{2(2-\alpha)r}{1-r^2}\right).
	\end{equation}
	For $1/2\le a\le3/2$, the distance from the real point $a$ to $\partial\Om$ is $a-1/2$. At the candidate radius in \eqref{p3eq:Rbeta0}, we have $r<1/4.$ Therefore, we get the centre in the range   $1\le a_\alpha(r)\le(1+r^2)/(1-r^2)<3/2$. The disk in \eqref{p3eq:disk0} is contained in $\Om$ for smaller $r$ whenever
	\[
	\frac{2(2-\alpha)r}{1-r^2}\le a_\alpha(r)-\frac12,
	\]
	which simplifies to \eqref{p3eq:quadbeta0} with the left side nonnegative. This proves the radius bound.
	
	For \eqref{p3eq:falpha0}, choose $g(z)=z/(1+z)^{2(1-\alpha)}$ and $p(z)=(1-z)/(1+z)$. Both factors belong to the required classes and $zf_{\alpha,0}'=g p$. At $z=R_{\alpha,0}$,
	\[
	1+\frac{zf_{\alpha,0}''(z)}{f_{\alpha,0}'(z)}
	=1-\frac{(3-2\alpha)z}{1+z}-\frac{z}{1-z}=\frac12,
	\]
	where the last equality follows from \eqref{p3eq:quadbeta0}. Thus the radius is sharp.
\end{proof}

As a special case of the preceding result, we obtain the
sharp uniform convexity radius for the class
$\mathcal J(1/2,0)$. The corresponding extremal function
admits a simple explicit representation, as stated below.

\begin{corollary} 
	For the class $\Jc(1/2,0)$,
	\[
	R_{1/2,0}=3-2\sqrt2.
	\]
	Sharpness given by the function with the branch of the logarithm chosen to vanish at the origin, is
	\begin{equation}\label{p3eq:correctextremal}
		f(z)=\frac{2z}{1+z}-\log(1+z).
	\end{equation}
	Its rotation $-f(-z)=2z/(1-z)+\log(1-z)$ is equally extremal.
\end{corollary}
\begin{proof}

	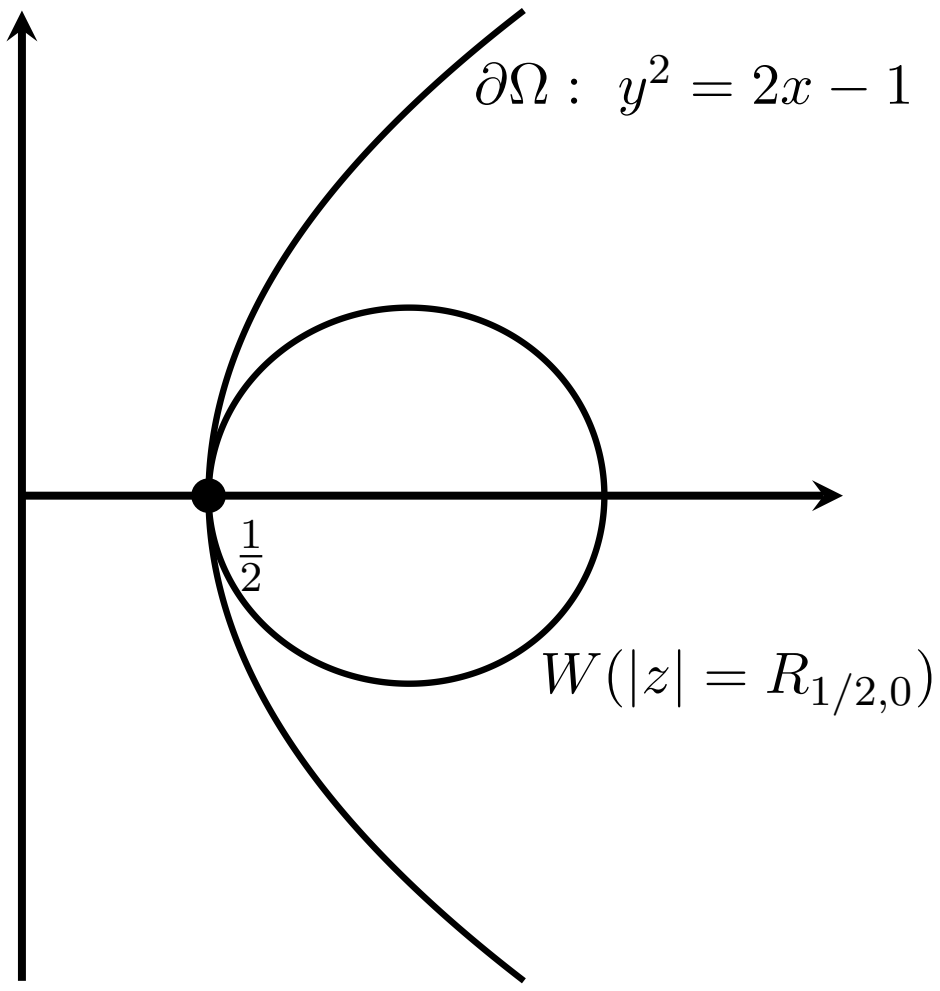
\begin{figure}[h]
		\centering
		\begin{tikzpicture}
			\pgfmathsetmacro{\rzero}{3-2*sqrt(2)}
			\pgfmathsetmacro{\rsq}{\rzero*\rzero}
			
			\begin{axis}[
				axis lines=middle,
				xlabel={ },
				ylabel={ },
				xmin=0, xmax=2.2,
				ymin=-1.3, ymax=1.3,
				xtick={0},
				ytick={0},
				axis equal image,
				width=8cm,
				height=8cm,
				clip=false,
				line width=1.5pt,
				every axis plot/.append style={line width=1.5pt}
				]
				
				\addplot[
				domain=-1.3:1.3,
				samples=200,
				very thick,
				black
				]
				({(x^2+1)/2},{x});
				
				\addplot[
				domain=0:360,
				samples=400,
				very thick,
				black
				]
				(
				{1 - 2*(\rzero*cos(x) + \rsq)/(1 + 2*\rzero*cos(x) + \rsq)
					- (\rzero*cos(x) - \rsq)/(1 - 2*\rzero*cos(x) + \rsq)},
				{-2*\rzero*sin(x)/(1 + 2*\rzero*cos(x) + \rsq)
					- \rzero*sin(x)/(1 - 2*\rzero*cos(x) + \rsq)}
				);
				
				\addplot[
				only marks,
				mark=*,
				mark size=2.5pt,
				black
				]
				coordinates {(0.5,0)};
				
				\node[
				anchor=north west,
				font=\small
				] at (axis cs:0.5,0)
				{$\frac12$};
				
				\node[
				font=\small,
				align=center
				] at (axis cs:1.8,1.1)
				{$\partial\Omega:\ y^2=2x-1$};
				
				\node[
				font=\small,
				align=center
				] at (axis cs:1.92,-0.5)
				{$W(\lvert z\rvert=R_{1/2,0})$};
				
			\end{axis}
		\end{tikzpicture}
		\caption{The boundary of the parabolic region and the image of
			$|z|=R_{1/2,0}$ under the extremal function
			$f(z)=\dfrac{2z}{1+z}-\log(1+z)$,
			where $R_{1/2,0}=3-2\sqrt2$.}
		\label{fig:sharpness_extremal}
	\end{figure}

	With $\alpha=1/2$, \eqref{p3eq:falpha0} integrates to \eqref{p3eq:correctextremal} and the radius \(R_{1/2,0}=3-2\sqrt2\) follows from \eqref{p3eq:Rbeta0}.
\end{proof}

\begin{lemma} \label{p3lem:half}
	If $p\in\Pc(1/2)$ and $|z|=r\le1/3$, then
	\begin{equation}\label{p3eq:half}
		\left|\frac{zp'(z)}{p(z)}-\frac{r^2}{1-r^2}\right|\le\frac{r}{1-r^2}.
	\end{equation}
	The disk estimate is sharp.
\end{lemma}

\begin{proof}
	Since $p\in\Pc(1/2)$, there exists a Schwarz function $\omega$ such that \(p\) can be written as 
	\(
	p(z)=1/(1-\omega(z)).
	\)
	For $|z|=r$ and let
	$t=\omega(z)$, by Schwarz's lemma, $|t|\le r$. Dieudonn\'e's
	lemma gives
	\[
	\left|\frac{zp'(z)}{p(z)}-\frac{t}{1-t}\right|
	\le
	\frac{r^2-|t|^2}{(1-r^2)|1-t|}.
	\]
	Using the following identity,
	\[
	\frac{t}{1-t}-\frac{r^2}{1-r^2}
	=\frac{t-r^2}{(1-t)(1-r^2)}
	\]
	the inequality becomes
	\[
	\left|\frac{zp'(z)}{p(z)}-\frac{r^2}{1-r^2}\right|
	\le
	\frac{|t-r^2|+r^2-|t|^2}
	{(1-r^2)|1-t|}.
	\]
	Let 
	\(
	A=|t-r^2|,\, B=r|1-t|.
	\)
	A direct calculation yields
	\[
	B^2-A^2=(r^2-|t|^2)(1-r^2).
	\]
	Moreover,
	\(
	A+B\le 2r(1+r)\le1-r^2,
	\)
	since $|t|\le r\le1/3$. Thus, for $r>0$,
	\[
	B-A=\frac{(r^2-|t|^2)(1-r^2)}{A+B}
	\ge r^2-|t|^2.
	\]
	Therefore we have 
	\(
	|t-r^2|+r^2-|t|^2\le r|1-t|.
	\)
	This proves the required inequality and hence \eqref{p3eq:half}.
	The case $r=0$ is immediate.  Sharpness is given by the function \(\omega(z)=-z.\)
\end{proof}

The above lemma generalizes Lemma 2.4 of \cite{MR0264047} for \(r\leq 1/3\). We use the resulting disk estimate for \(\mathcal{P}(1/2)\) to obtain a sharp radius.  This allows us to obtain a sharp radius without minimizing with respect to \(t\).
\begin{theorem}[$\beta=1/2$]
	If $0\le\alpha\le1/2$, then
	\begin{equation*}
		R_{\alpha,1/2}=\frac{1}{5-4\alpha}.
	\end{equation*}
	The radius is sharp for
	\begin{equation*}
		f_{\alpha,1/2}(z)=\int_0^z\frac{d\zeta}{(1+\zeta)^{3-2\alpha}}.
	\end{equation*}
\end{theorem}

\begin{proof}
	Since $R_{\alpha,1/2}\le 1/3,$ for $0\le\alpha\le1/2,$  Lemmas~\ref{p3starlikedisklemma} and \ref{p3lem:half} when applied on \eqref{p3Weqn} we have
	\begin{equation*}
		\left|W_f(z)-\frac{1+2(1-\alpha)r^2}{1-r^2}\right|
		\le\frac{(3-2\alpha)r}{1-r^2}
		\qquad (|z|=r\le 1/3).
	\end{equation*}
	The center is real and lies in $[1,3/2]$. Therefore, the disk is contained in $\Om$ provided
	\[
	\frac{(3-2\alpha)r}{1-r^2}
	\le \frac{1+2(1-\alpha)r^2}{1-r^2}-\frac12.
	\]
	After multiplication by $2(1-r^2)$ and factorization, this becomes
	\[
	(1-r)\bigl(1-(5-4\alpha)r\bigr)\ge0.
	\]
	Therefore each $f\in\Jc(\alpha,1/2)$ is uniformly convex for $|z|<1/(5-4\alpha)$. 
	For sharpness, choose $g(z)=z/(1+z)^{2(1-\alpha)}$ and $p(z)=1/(1+z)\in\Pc(1/2)$. Then
	\[
	W_{f_{\alpha,1/2}}(z)=1-\frac{(3-2\alpha)z}{1+z}.
	\]
	At $z=1/(5-4\alpha)$ this is equal to $1/2$, proving sharpness.
\end{proof}

\begin{corollary}
	The following radii are exact:
	\[
	R_{0,1/2}=\frac15,\qquad
	R_{1/4,1/2}=\frac14,\qquad
	R_{1/2,1/2}=\frac13.
	\]
	In particular, the sharp radius of the class $\Jc(1/2,1/2)$ is $1/3$, improving the value $2-\sqrt3$.
\end{corollary}

\section{The limiting case \texorpdfstring{$\beta\rightarrow1$}{beta tending to 1}}
We next consider the limiting class in which the Carath\'eodory factor becomes constant. Put
\[
\mathcal I(\alpha)=\left\{f\in\A:zf'(z)=g(z)\text{ for some }g\in\St(\alpha)\right\}.
\]
Then $W_f=zg'/g$, and Lemma~\ref{p3starlikedisklemma} reduces problem from containment of \eqref{p3eq:exactunion} to the containment of one disk in $\Om$.

\begin{theorem}
	For $0\le\alpha<1$, the radius of uniform convexity of $\mathcal I(\alpha)$ is
	\begin{equation}\label{p3eq:Rlimit}
		R_{\mathcal I(\alpha)}=
		\begin{cases}
			\dfrac1{3-4\alpha},&0\le\alpha\le\dfrac14,\\[6pt]
			\sqrt\alpha,&\dfrac14\le\alpha<1.
		\end{cases}
	\end{equation}
	Furthermore,
	\begin{equation*}
		\lim_{\beta\rightarrow1}R_{\alpha,\beta}=R_{\mathcal I(\alpha)}.
	\end{equation*}
	This result is sharp.
\end{theorem}

\begin{proof}
	We first determine the sharp uniform convexity radius of
	$\mathcal I(\alpha)$. Since $p\equiv1$ in this class, we have
	\[
	W_f(z)=\frac{zg'(z)}{g(z)}.
	\]
	By Lemma~\ref{p3starlikedisklemma}, for $|z|=r$, the variability
	region of $W_f(z)$ is the closed disk
	\(
	\overline D(a_\alpha(r),d_\alpha(r)).
	\)
	Thus, this disk is contained in $\Om$ if
	$d_\alpha(r)\le\delta(a_\alpha(r))$, where $\delta(a)$
	denotes the distance from the real point $a$ to
	$\partial\Omega$.
	As given in \cite{MR1415180},
	\[
	\delta(a)=
	\begin{cases}
		a-\dfrac12,&\dfrac12\le a\le\dfrac32,\\[4pt]
		\sqrt{2(a-1)},&a\ge\dfrac32.
	\end{cases}
	\]
	The centre $a_\alpha(r)=3/2$ if 
	$r=(5-4\alpha)^{-1/2}$. Therefore, when 	$r\le (5-4\alpha)^{-1/2}$ the
	containment condition is
	$d_\alpha(r)\le a_\alpha(r)-1/2,$ which is equivalent to
	\[
	1-4(1-\alpha)r+(3-4\alpha)r^2\ge 0.
	\]
	The first positive root is $r=1/(3-4\alpha)$. 
	It occurs at or before the centre reaches $3/2.$  Therefore, $1/(3-4\alpha)\le (5-4\alpha)^{-1/2} $ which gives
	$0\le\alpha\le1/4$. Hence,
	\[
	R_{\mathcal I(\alpha)}=\frac{1}{3-4\alpha},
	\qquad 0\le\alpha\le\frac14.
	\]
	For $\alpha\ge1/4$, the centre reaches $3/2$ before
	the disk loses containment. In this case, the
	condition $d_\alpha(r)\le\delta(a_\alpha(r))$ becomes
	\(
	d_\alpha(r)^2\le2(a_\alpha(r)-1),
	\)
	which is equivalent to $r^2\le\alpha$. Therefore,
	\[
	R_{\mathcal I(\alpha)}=\sqrt{\alpha},
	\qquad \frac14\le\alpha<1.
	\]
	The sharpness follows from Lemma~\ref{p3starlikedisklemma}, since an extremal function $g$
	can be chosen so that $zg'(z)/g(z)$ reaches $\partial\Om$ for the corresponding
	radius. This proves \eqref{p3eq:Rlimit}.

	Since
	$\mathcal I(\alpha)\subset\mathcal J(\alpha,\beta)$
	for every $\beta<1$, we have
	\(
	R_{\alpha,\beta}\le R_{\mathcal I(\alpha)}.
	\)
	Also, $\mathcal J(\alpha,\beta_2)\subset
	\mathcal J(\alpha,\beta_1)$ whenever
	$\beta_1<\beta_2$. Hence, $R_{\alpha,\beta}$
	is nondecreasing with respect to $\beta$.
	For $p\in\Pc(\beta)$, let 
	\[
	p(z)=\beta+(1-\beta)P(z),
	\qquad P\in\Pc(0).
	\]
	By the Carath\'eodory estimates for \(\mathcal{P}(0)\), and fixed
	$r<1$, we have
	\[
	\left|\frac{zp'(z)}{p(z)}\right|
	\le \frac{2r(1-\beta)}{\beta(1-r)^2}\rightarrow 0 \text{ as } \beta \rightarrow 1^-
	\qquad |z|\le r.
	\] 
	Now if $r<R_{\mathcal I(\alpha)}$, the exact variability
	region of $zg'(z)/g(z)$ lies strictly inside $\Om$
	for $|z|\le r$. Since this region is compact, its
	distance from $\partial\Om$ is positive. On the
	other hand, from \eqref{p3Weqn},
	$W_f(z)\in\Om$ for all
	$|z|\le r$ and $f\in\mathcal J(\alpha,\beta)$,
	provided $\beta$ is sufficiently close to $1$.
	Therefore, we have 
	\[
	\liminf_{\beta\to1^-}R_{\alpha,\beta}
	\ge r.
	\]
	Letting $r\to R_{\mathcal I(\alpha)}$ and since  $R_{\alpha,\beta}\le R_{\mathcal I(\alpha)}$,
	we have
	\(
	\lim_{\beta\to1^-}R_{\alpha,\beta}
	=R_{\mathcal I(\alpha)}.
	\)
\end{proof}

\section{Ma--Minda convexity radii}
We now replace the parabolic region by the image of an arbitrary Ma--Minda
function.  Let $\varphi$ be univalent in $\D$ with $\varphi(0)=1$ and
$\Rea\varphi>0$, and suppose that $\Omega_\varphi=\varphi(\D)$ is symmetric
about the real axis and starlike with respect to $1$.  A function satisfying all the above conditions are called Ma-Minda function\cite{MR1343506}.  The associated
Ma--Minda convexity class is
\begin{equation*}
	\mathcal C(\varphi)=\left\{f\in\A:
	1+\frac{zf''(z)}{f'(z)}\prec\varphi(z)\right\}.
\end{equation*}
Let \(f_r=r^{-1}f(rz)\) for \(0<r<1.\) The radius of $\mathcal C(\varphi)$ in $\Jc(\alpha,\beta)$ is the largest
$R\le1$ such that  $f_r\in\mathcal C(\varphi)$ for every
$f\in\Jc(\alpha,\beta)$ and $0<r<R$. Since $\varphi$ is univalent and $W_f(0)=\varphi(0)=1$,
it suffices to show that
$W_{f_r}(\mathbb D_r)\subset\Omega_\varphi$,
where $r$ denotes the Ma--Minda convexity radius.
Let $\delta_\varphi(c)=\operatorname{dist}\bigl(c,\C\setminus\Omega_\varphi\bigr)$.
This distance is zero when $c\notin\Omega_\varphi$.  For $0\le r<1$,
let
\begin{align}\label{p3eq:GM}
	G_{\alpha,\beta}^{\varphi}(r)
	=\min_{|t|\le r}\bigg\{&\delta_\varphi\bigl(a_\alpha(r)+V_\beta(t)\bigr)
	-d_\alpha(r)-E_\beta(r,t)\bigg\}.
\end{align}
The distance to the closed set $\C\setminus\Omega_\varphi$ is a
continuous function, and the centers and radii in \eqref{p3eq:exactunion}
is continuous in $r$ and $t$.  If we take $t=ru$, $|u|\le1$, then 
the minimum is taken over a fixed compact disk, hence $G_{\alpha,\beta}^{\varphi}$ is continuous.  At $r=0$ the variability region is the singleton set $\{1\}$, and hence
$G_{\alpha,\beta}^{\varphi}(0)=\delta_\varphi(1)>0$.  

\begin{theorem} 
	Let $0\le\alpha,\beta<1$ and let $\varphi$ be a Ma-Minda function.  Then \(G_{\alpha,\beta}^{\varphi}\) has a zero in
	$(0,1)$.  The radius of $\mathcal C(\varphi)$ in
	$\Jc(\alpha,\beta)$ is
	\begin{equation}\label{p3eq:RMM}
		R_{\mathcal C(\varphi)}\bigl(\Jc(\alpha,\beta)\bigr)
		=\min\{r\in(0,1):G_{\alpha,\beta}^{\varphi}(r)=0\}.
	\end{equation}
	At the extremal radius a boundary point of $\Omega_\varphi$ is attained
	by $1+rf''(r)/f'(r)$ for some $f\in\Jc(\alpha,\beta)$ for appropriate choice of starlike function  of the form \eqref{p3eq:phiext} and the Schwarz
	function associated with the Carath\'eodory function to be a Blaschke
	product of degree at most two.
\end{theorem}

\begin{proof}
	
	For notational convenience, we write $G$ instead of
	$G_{\alpha,\beta}^{\varphi}$ and \(R\) for \(R_{\mathcal C(\varphi)}\bigl(\Jc(\alpha,\beta)\bigr).\)
	The disk in
	\eqref{p3eq:exactunion} corresponding to $t=0$ has center $a_\alpha(r)$
	and radius $d_\alpha(r)+2(1-\beta)r^2/(1-r^2)$.  Its leftmost point is
	\[
	\alpha+(1-\alpha)\frac{1-r}{1+r}
	-\frac{2(1-\beta)r^2}{1-r^2},
	\]
	which tends to $-\infty$ as $r\rightarrow1$.  Therefore, $G$ eventually becomes negative.  Since by the definition of Ma-Minda function, we have
	$\Omega_\varphi\subset\{w:\Rea w>0\}$, this variability disk cannot
	remain inside $\Omega_\varphi$ for all $r<1$.  Therefore $G(r)<0$
	for some $r$, and its first zero exists because $G(0)=\delta_\varphi(1)>0$ and \(G\) is continuous.
	For a given center $c$ and radius $\rho\ge0$, the closed disk
	$\overline D(c,\rho)$ lies in $\Omega_\varphi$ precisely when
	$\rho<\delta_\varphi(c)$ and if  $\rho=\delta_\varphi(c),$ and the centre \(c\) belongs to  $\Omega_\varphi$, then the leftmost end point touches $\partial\Omega_\varphi$.  Therefore, from proposition~\ref{p3unionlem}
	we have that $G(r)>0$ is sufficient to prove that every
	possible value of $W_f$ on $|z|=r$ belongs to $\Omega_\varphi$.
	Continuity and the definition of the first zero show that this holds
	for every smaller radius.  At the first zero, let $t_0$ be the point where the minimum is attained in \eqref{p3eq:GM},
	then $\delta_\varphi(c_0)=\rho_0>0$, where
	\[
	c_0=a_\alpha(R)+V_\beta(t_0),\qquad
	\rho_0=d_\alpha(R)+E_\beta(R,t_0).
	\]
	Choose a point $w_0\in\partial\Omega_\varphi$ that is
	nearest to $c_0$. Since the disk
	$\overline D(c_0,\rho_0)$ is an exact variability disk
	and $w_0$ lies on its boundary, Lemmas~\ref{p3dieulemma}--\ref{p3starlikedisklemma}
	provides a function
	$f\in\Jc(\alpha,\beta)$ such that $W_f(R)=w_0$.
	Thus, $W_f(R)$ reaches the boundary of
	$\Omega_\varphi$, so no larger radius can work for
	the entire class. This proves sharpness.
	
\end{proof}

\begin{remark}
	Suppose $\varphi$ extends continuously and one-to-one
	to the unit circle and maps it onto $\partial\Omega_\varphi$, then for
	$c\in\Omega_\varphi$ we have 
	\begin{equation*}
		\delta_\varphi(c)=\min_{0\le\theta\le2\pi}
		|c-\varphi(e^{i\theta})|.
	\end{equation*}
	Consequently, the radius in \eqref{p3eq:RMM}
	can be determined by minimizing over the real and
	imaginary parts of $t$ and the boundary parameter
	$\theta$. For Ma-minda functions with unbounded boundaries, the distance definition
	\eqref{p3eq:GM} is applied.
\end{remark}

\section{Real-Centred Disks and Sharpness Analysis}

We now apply the disk estimates and extremal constructions
obtained in the previous section to determine sharp radii
corresponding to prescribed real-axis bounds. We first
consider the cases $\beta=0$ and $\beta=1/2$, for which
the variability disks and their real endpoints have
explicit expressions.

For \text{\(\beta=0,\)} \, $0\le\alpha<1$ and $0<r<1$, let 
\begin{align}\label{p3eq:endpoints0}
	L_{\alpha,0}(r)&=a_\alpha(r)-d_\alpha(r)
	=\frac{1-2(2-\alpha)r+(1-2\alpha)r^2}{1-r^2},\\ \notag
	U_{\alpha,0}(r)&=a_\alpha(r)+d_\alpha(r)
	=\frac{1+2(2-\alpha)r+(1-2\alpha)r^2}{1-r^2}.
\end{align}
From the proof of Theorem~\ref{p3beta0} we get 
\begin{equation}\label{p3eq:diskbeta0MM}
	W_f(z)\in\overline D\left(a_\alpha(r),
	d_\alpha(r)\right),\qquad |z|=r,
	\quad f\in\Jc(\alpha,0).
\end{equation}
The two real endpoint of the disk \eqref{p3eq:diskbeta0MM} is exactly \eqref{p3eq:endpoints0} and each of these end points are individually attained by the functions: 
\begin{equation}\label{p3eq:extpm}
	f_{\alpha,0}^{\pm}(z)
	=\int_0^z\frac{1\pm\zeta}{(1\mp\zeta)^{3-2\alpha}}\,d\zeta,
	\quad
	W_{f_{\alpha,0}^{\pm}}(r)=
	\begin{cases}U_{\alpha,0}(r),&+,\\L_{\alpha,0}(r),&-.
	\end{cases}
\end{equation}
The required factorization is obtained by choosing
$g^\pm(z)=z/(1\mp z)^{2(1-\alpha)}$ and
$p^\pm(z)=(1\pm z)/(1\mp z)$.

For $\beta=1/2$ and $r\le1/3$, the variability disk is given by  Lemma~\ref{p3lem:half} 
\begin{equation}\label{p3eq:diskbetahalfMM}
	W_f(z)\in\overline D\left(b_\alpha(r),h_\alpha(r)\right),\quad
	b_\alpha(r)=\frac{1+2(1-\alpha)r^2}{1-r^2},\quad
	h_\alpha(r)=\frac{(3-2\alpha)r}{1-r^2}.
\end{equation}
Its real endpoints of this disk are given by
\begin{equation*}
	L_{\alpha,1/2}(r)=\frac{1-2(1-\alpha)r}{1+r},\qquad
	U_{\alpha,1/2}(r)=\frac{1+2(1-\alpha)r}{1-r},
\end{equation*}
and are attained, respectively, by
\begin{equation}\label{p3eq:exthalfpm}
	f_{\alpha,1/2}^{\pm}(z)
	=\int_0^z\frac{d\zeta}{(1\mp\zeta)^{3-2\alpha}}.
\end{equation}
The signs are the same as in \eqref{p3eq:extpm}.

We now define functions that give the radius at which the left and right endpoints attain prescribed values.
Define, for $0\le\ell<1<u\le+\infty$,
\begin{align*}
	\mathscr L_\alpha(\ell)
	&=\frac{1-\ell}{(2-\alpha)+
		\sqrt{(2-\alpha)^2-(1-\ell)(1-2\alpha+\ell)}},\\
	\mathscr U_\alpha(u)
	&=\frac{u-1}{(2-\alpha)+
		\sqrt{(2-\alpha)^2+(u-1)(u+1-2\alpha)}}\quad(u<+\infty),
\end{align*}
with $\mathscr U_\alpha(+\infty)=1$.  These are the unique roots
in $(0,1)$ of $L_{\alpha,0}(r)=\ell$ and
$U_{\alpha,0}(r)=u$, respectively.  Similarly, define
\begin{equation*}
	\mathscr L^{(1/2)}_\alpha(\ell)=
	\frac{1-\ell}{2-2\alpha+\ell},\qquad
	\mathscr U^{(1/2)}_\alpha(u)=
	\frac{u-1}{u+2-2\alpha},
\end{equation*}
where again $\mathscr U^{(1/2)}_\alpha(+\infty)=1$.

\begin{proposition} \label{p3prop:diskprinciple}
	Suppose that $\Omega$ is a domain containing $1$, whose
	boundary intersects the real axis at $\ell<1<u$, where
	$u\le+\infty$. If the disk in \eqref{p3eq:diskbeta0MM}
	is contained in $\Omega$ for $0\le r<r_0$, with
	\[
	r_0=\min\{\mathscr L_\alpha(\ell),
	\mathscr U_\alpha(u)\},
	\]
	then $r_0$ is the sharp $\Omega$-convexity radius
	for $\Jc(\alpha,0)$.
	Furthermore, if $r_1\le1/3$ and the disk in
	\eqref{p3eq:diskbetahalfMM} is contained in $\Omega$
	for $0\le r<r_1$, where
	\[
	r_1=\min\bigl\{
	\mathscr L^{(1/2)}_\alpha(\ell),
	\mathscr U^{(1/2)}_\alpha(u)
	\bigr\},
	\]
	then $r_1$ is the sharp $\Omega$-convexity radius
	for $\Jc(\alpha,1/2)$.
\end{proposition}

\begin{proof}
	
	The disk in \eqref{p3eq:diskbeta0MM} or
	\eqref{p3eq:diskbetahalfMM} being contained in $\Omega$
	for all radii below the candidate value gives the
	corresponding lower bound for the $\Omega$-convexity radius. At $r=r_0$, one of the real endpoints of the disk
	reaches the corresponding boundary point of $\Omega$.
	By \eqref{p3eq:extpm}, the corresponding extremal function
	attains this endpoint. Since the required convexity condition fails for every
	radius larger than $r_0$, the radius $r_0$ is sharp.  For \(\beta=1/2\), a similar argument is true, with the extremal functions given in \eqref{p3eq:exthalfpm}.
\end{proof}


We first apply Proposition~\ref{p3prop:diskprinciple}
to the Janowski domains. Using the real-axis boundary
points of these domains, we obtain the following sharp
$\Omega$-convexity radii.  For real $-1\le B<A\le1$, the Janowski extremal function \cite{MR0328059} is given by
\[
\varphi_{A,B}(z)=\frac{1+Az}{1+Bz}.
\]
Its image is a disk if $B>-1$, and a right half-plane if $B=-1$.
So, the two real end points of the image of \(\varphi\) are
\begin{equation}\label{p3eq:janends}
	\ell=\frac{1-A}{1-B},\qquad
	u=\begin{cases}\dfrac{1+A}{1+B},&B>-1,\\+\infty,&B=-1,\end{cases}
\end{equation}
we have $0\le\ell<1<u$, and for a real center
$a\in(\ell,u)$,
\begin{equation*}
	\delta_{\varphi_{A,B}}(a)=\min\{a-\ell,u-a\}.
\end{equation*}

\begin{theorem} \label{p3thm:janowski}
	Let $0\le\alpha<1$ and $-1\le B<A\le1$, and set $\ell,u$ as
	in \eqref{p3eq:janends}.  Then
	\begin{equation}\label{p3eq:janR0}
		R_{\mathcal C(\varphi_{A,B})}\bigl(\Jc(\alpha,0)\bigr)
		=\min\{\mathscr L_\alpha(\ell),\mathscr U_\alpha(\nu)\}.
	\end{equation}
	In particular, the radius of convexity of order $\gamma$,
	$0\le\gamma<1$, for $\Jc(\alpha,0)$ is
	\begin{equation}\label{p3eq:convorder}
		R_{\mathcal C(\gamma)}\bigl(\Jc(\alpha,0)\bigr)
		=\mathscr L_\alpha(\gamma).
	\end{equation}
	Also, if
	\(
	\min\{\mathscr L^{(1/2)}_\alpha(\ell),
	\mathscr U^{(1/2)}_\alpha(\nu)\}\le1/3,
	\)
	then the Janowski convexity radius for $\Jc(\alpha,1/2)$ is
	\begin{equation}\label{p3eq:janRhalf}
		R_{\mathcal C(\varphi_{A,B})}\bigl(\Jc(\alpha,1/2)\bigr)
		=\min\{\mathscr L^{(1/2)}_\alpha(\ell),
		\mathscr U^{(1/2)}_\alpha(\nu)\}.
	\end{equation}
\end{theorem}

\begin{proof}
	For $B>-1$, the image of the Janowski function \(\varphi_{A,B}\) is a disk having center $(\ell+u)/2$
	and radius $(u-\ell)/2$, and for $B=-1$ it is the half-plane
	$\Rea w>\ell$ where \(\ell \text{ and } u \) are given by \eqref{p3eq:janends}.  Thus a disk centered on the real axis and having
	real endpoints $L(r),U(r)$ lies in the Janowski domain \(\varphi_{A,B}(\mathbb{D}), \) when
	$L(r)>\ell$ and $U(r)<u$.  Considered as functions of $r$, $L_{\alpha,0}(r)$ is strictly
	decreasing and $U_{\alpha,0}(r)$ is strictly increasing
	on $(0,1)$, with both functions tending to $1$ as
	$r\to0^+$. As $r$ increases from zero, the left endpoint
	$L_{\alpha,0}(r)$ decreases from $1$, while the right
	endpoint $U_{\alpha,0}(r)$ increases from $1$.  Therefore, the first contact with the real boundary points
	$\ell$ and $u$ occurs at
	$r=\min\{\mathscr L_\alpha(\ell),
	\mathscr U_\alpha(u)\}$, as given in
	\eqref{p3eq:janR0}. By Proposition~\ref{p3prop:diskprinciple},
	the corresponding endpoint is attained by an extremal
	function in $\Jc(\alpha,0)$. Hence, the convexity radius
	cannot be increased, and the radius in \eqref{p3eq:janR0}
	is sharp. In particular, $B=-1$ and $A=1-2\gamma$ describe the
	half-plane $\Rea w>\gamma$, which proves \eqref{p3eq:convorder}.
	For $\beta=1/2$, the same argument applies if $r\le1/3$. Thus,
	\eqref{p3eq:janRhalf} follows whenever
	\(
	\min\left\{
	\mathscr L^{(1/2)}_\alpha(\ell),
	\mathscr U^{(1/2)}_\alpha(\nu)
	\right\}\le1/3.
	\)
	If
	\(
	\min\{\mathscr L^{(1/2)}_\alpha(\ell),
	\mathscr U^{(1/2)}_\alpha(\nu)\}\ge1/3,
	\) then \eqref{p3eq:RMM} gives the convexity radius.
\end{proof}

\begin{corollary}
	For $\varphi(z)=1+\eta z$, $0<\eta\le1$,
	\[
	R_{\mathcal C(1+\eta z)}\bigl(\Jc(\alpha,0)\bigr)
	=\mathscr U_\alpha(1+\eta).
	\]
	If $\eta/(3+\eta-2\alpha)\le1/3$, then
	\[
	R_{\mathcal C(1+\eta z)}\bigl(\Jc(\alpha,1/2)\bigr)
	=\frac{\eta}{3+\eta-2\alpha}.
	\]
	Both formulas are sharp.  In particular, taking $\eta=1$ gives the
	convexity condition $|zf''(z)/f'(z)|<1$.
\end{corollary}

\begin{proof}
	The Janowski endpoints are $\ell=1-\eta$ and $u=1+\eta$.
	As the centers in \eqref{p3eq:diskbeta0MM} and
	\eqref{p3eq:diskbetahalfMM} are greater than $1$ for $r>0$, the first
	disk contact is necessarily at the right endpoint. Then from
	Theorem~\ref{p3thm:janowski} we get the radius results.
\end{proof}


We next consider some Ma--Minda classes associated with
the lemniscate, exponential, cardiod and nephroid
domains. The following real-centered disk inclusions are standard:
\begin{align}\label{p3eq:domain-disc-lemmas}
	\overline D(a,\sqrt2-a)&\subset\overline{\Omega_{\rm L}}
	&&\left(\frac{2\sqrt2}{3}\le a<\sqrt2\right),\\ \notag
	\overline D(a,a-e^{-1})&\subset\overline{\Omega_{\rm e}}
	&&\left(1\le a\le\frac{e+e^{-1}}2\right),\\ \notag
	\overline D(a,a-1+e^{-1})&\subset\overline{\Omega_{\wp}}
	&&\left(1\le a\le1+\frac{e-e^{-1}}2\right),\\ \notag
	\overline D(a,5/3-a)&\subset\overline{\Omega_{\rm Ne}}
	&&\left(1\le a<5/3\right),
\end{align}
where
\begin{align*}
	\Omega_{\rm L}&=\sqrt{1+\D},
	&\Omega_{\rm e}&=e^{\D},\\
	\Omega_{\wp}&=\{1+ze^z:z\in\D\},
	&\Omega_{\rm Ne}&=\{1+z-z^3/3:z\in\D\}.
\end{align*}
The disk inclusions for the lemniscate, exponential,
cardioid and nephroid domains are established in
\cite{MR2989285,MR3394060,MR4216363,MR4190740}, respectively.
In each case, the disk radius is the distance
from its centre $a$ to the corresponding real boundary
point, namely, $\sqrt2$, $e^{-1}$, $1-e^{-1}$ and
$5/3$, respectively. The disk lies strictly inside
the corresponding domain whenever its radius is
strictly smaller than the real-axis boundary point of the domain.

\begin{theorem}[\(\beta=0\)]
	
	For every $0\le\alpha<1$, the following radii are sharp:
	\begin{align*}
		R_{\mathcal C(\sqrt{1+z})}\bigl(\Jc(\alpha,0)\bigr)
		&=\mathscr U_\alpha(\sqrt2),\\
		R_{\mathcal C(e^z)}\bigl(\Jc(\alpha,0)\bigr)
		&=\mathscr L_\alpha(e^{-1}),\\
		R_{\mathcal C(1+ze^z)}\bigl(\Jc(\alpha,0)\bigr)
		&=\mathscr L_\alpha(1-e^{-1}),\\
		R_{\mathcal C(1+z-z^3/3)}\bigl(\Jc(\alpha,0)\bigr)
		&=\mathscr U_\alpha(5/3).
	\end{align*}
	The sharpness is attained by \(f_{\alpha,0}^{+}\) in the lemniscate and nephroid cases and by \(f_{\alpha,0}^{-}\) in the exponential and cardioid cases, where these functions are given in \eqref{p3eq:extpm}.
\end{theorem}

\begin{proof}
	For the lemniscate and nephroid domains, respectively, define the
	candidate radii by
	\(
	r_*=\mathscr U_\alpha(\sqrt{2})
	\quad\text{and}\quad
	r_*=\mathscr U_\alpha(5/3).
	\) By the definition
	of $\mathscr U_\alpha$, the right endpoint of the disk
	\eqref{p3eq:diskbeta0MM} satisfies
	\(
	U_{\alpha,0}(r_*)=\sqrt{2}
	\text{  or  }
	U_{\alpha,0}(r_*)=5/3,
	\)
	respectively which are the rightmost boundary point of the domains.   Moreover, since $U_{\alpha,0}(r)$ is strictly
	increasing on $(0,1)$ and 
	\[
	U_{\alpha,0}\left(\frac13\right)
	=\frac{11-4\alpha}{4}
	>\frac53>\sqrt{2}
	\qquad (0\leq\alpha<1),
	\]
	we have $r_*<1/3$ in both cases.
	For $0\leq r\leq r_*$, the centre of the disk satisfies
	\[
	1\leq a_\alpha(r)
	\leq a_\alpha\left(\frac13\right)
	=\frac{5-2\alpha}{4}
	\leq\frac54.
	\]
	In particular,
	\[
	\frac{2\sqrt{2}}{3}<a_\alpha(r)<\sqrt{2},
	\qquad
	1\leq a_\alpha(r)<\frac53.
	\]
	Thus, the hypotheses in
	\eqref{p3eq:domain-disc-lemmas} is satisfied for both domains. Since
	\(
	d_\alpha(r) \) is \(U_{\alpha,0}(r)-a_\alpha(r),
	\)
	and $U_{\alpha,0}(r)\leq U_{\alpha,0}(r_*)$, we have
	\[
	d_\alpha(r)
	\leq U_{\alpha,0}(r_*)-a_\alpha(r)
	\leq U_{\alpha,0}(r_*)-a_\alpha(r_*),
	\]
	where the last inequality follows from the fact that
	$a_\alpha(r)$ is increasing on $(0,1)$. Consequently,
	\[
	d_\alpha(r)\leq
	\begin{cases}
		\sqrt{2}-a_\alpha(r),
		& \overline{D}\bigl(a_\alpha(r),d_\alpha(r)\bigr)
		\subseteq\overline{\Omega}_{L},\\[2mm]
		\displaystyle\frac53-a_\alpha(r),
		& \overline{D}\bigl(a_\alpha(r),d_\alpha(r)\bigr)
		\subseteq\overline{\Omega}_{Ne}.
	\end{cases}
	\]
	The results in \eqref{p3eq:domain-disc-lemmas}
	therefore imply that the disk \eqref{p3eq:diskbeta0MM} is contained
	in the corresponding domain for every $0\leq r\leq r_*$.
	At $r=r_*$, its right endpoint reaches the corresponding
	rightmost boundary point. Hence, the claimed radii are sharp.
	
	For the exponential and cardioid domains, respectively define the candidate radius by 
	\(
	r_*=\mathscr L_\alpha(e^{-1})
	\text{ and }
	r_*=\mathscr L_\alpha(1-e^{-1}).
	\)
	By the definition of $\mathscr L_\alpha$, the left
	endpoint of the disk \eqref{p3eq:diskbeta0MM} satisfies
	\(
	L_{\alpha,0}(r_*)=e^{-1}
	\text{ or }
	L_{\alpha,0}(r_*)=1-e^{-1},
	\)
	respectively. Since $L_{\alpha,0}(r)$ is strictly decreasing on
	$(0,1)$ and
	\[
	L_{\alpha,0}\left(\frac13\right)
	=\frac{2\alpha-1}{4}
	<e^{-1}<1-e^{-1},
	\qquad 0\leq\alpha<1,
	\]
	we have $r_*<1/3$ in both cases.  
	For $0\leq r\leq r_*$, the centre of the disk satisfies
	\[
	1\leq a_\alpha(r)
	\leq a_\alpha\left(\frac13\right)
	=\frac{5-2\alpha}{4}
	\leq\frac54<1+\frac{e-e^{-1}}{2}.
	\]
	From the above inequalities and we get the ranges for center given by
	\[
	a_\alpha(r)\in
	\left[1,\,1+\frac{e-e^{-1}}{2}\right]
	\quad\text{and}\quad
	a_\alpha(r)\in
	\left[1,\,1+\frac{e-e^{-1}}{2}\right],
	\]
	Therefore, the hypothesis in  \eqref{p3eq:domain-disc-lemmas} is satisfied. Since
	\(
	d_\alpha(r)=a_\alpha(r)-L_{\alpha,0}(r)
	\)
	and $L_{\alpha,0}(r)\geq L_{\alpha,0}(r_*)$ for
	$0\leq r\leq r_*$, we obtain
	\[
	d_\alpha(r)\leq
	\begin{cases}
		a_\alpha(r)-e^{-1},
		& \overline{D}\bigl(a_\alpha(r),d_\alpha(r)\bigr)\subset\Omega_e,\\[2mm]
		a_\alpha(r)-(1-e^{-1}),
		& \overline{D}\bigl(a_\alpha(r),d_\alpha(r)\bigr)\subset\Omega_{\wp}.
	\end{cases}
	\]
	Consequently, the results in
	\eqref{p3eq:domain-disc-lemmas} imply that the disk
	\eqref{p3eq:diskbeta0MM} is contained in the corresponding
	domain for every $0\leq r\leq r_*$.
	Since the boundary points of both domains are less than \(1\), while the centre \(a_\alpha(r)\) is greater than \(1\), the left endpoint of the disk is the one that reaches the boundary first. Moreover, these endpoints
	are attained by the extremal function $f_{\alpha,0}^{-}$
	in \eqref{p3eq:extpm}. Therefore, the convexity condition fails
	for every radius larger than $r_*$, proving sharpness.
\end{proof}

\begin{theorem}[\(\beta=1/2\)]
	The convexity radii for are given by
	\begin{align*}
		R_{\mathcal C(\sqrt{1+z})}\bigl(\Jc(\alpha,1/2)\bigr)
		&=\frac{\sqrt2-1}{\sqrt2+2-2\alpha}, &&0\leq\alpha<1,\\
		R_{\mathcal C(e^z)}\bigl(\Jc(\alpha,1/2)\bigr)
		&=\frac{1-e^{-1}}{2-2\alpha+e^{-1}},
		&&0\leq\alpha\leq 2e^{-1}-\frac12,\\
		R_{\mathcal C(1+ze^z)}\bigl(\Jc(\alpha,1/2)\bigr)
		&=\frac{e^{-1}}{3-2\alpha-e^{-1}},
		&&0\leq\alpha\leq\frac32-2e^{-1},\\
		R_{\mathcal C(1+z-z^3/3)}\bigl(\Jc(\alpha,1/2)\bigr)
		&=\frac{2}{11-6\alpha},
		&&0\leq\alpha\leq\frac56.
	\end{align*}
	All the above radii are sharp. The extremal functions are
	\(f_{\alpha,1/2}^{+}\) for the right-endpoint contacts and
	\(f_{\alpha,1/2}^{-}\) for the left-endpoint contacts, as
	given in \eqref{p3eq:extpm}.
\end{theorem}

\begin{proof}
	In the lemniscate case the candidate radius
	$r_*=(\sqrt2-1)/(\sqrt2+2-2\alpha)$ is strictly below $1/3$
	for every $0\le\alpha<1$.  For $r\le r_*$, the center in
	\eqref{p3eq:diskbetahalfMM} satisfies
	$1\le b_\alpha(r)\le11/8<\sqrt2$, so the lemniscate disk
	inclusion in \eqref{p3eq:domain-disc-lemmas} applies.
	The equation $b_\alpha(r_*)+h_\alpha(r_*)=\sqrt2$ is equivalent to
	$U_{\alpha,1/2}(r_*)=\sqrt2$.  Thus the radius follows,
	and the function $f_{\alpha,1/2}^{+}$ in \eqref{p3eq:exthalfpm} gives sharpness.
	
	For the exponential and cardioid targets, the stated range
	for $\alpha$ ensure that the candidate radius
	$r_*=\mathscr L^{(1/2)}_\alpha(\ell)$ satisfies $r_*\leq 1/3$.
	For $0\leq r\leq r_*$, the centre satisfies
	\(
	1\leq b_\alpha(r)\leq b_\alpha(1/3)=11/8.
	\)
	Thus, the centre lies within the required range in
	\eqref{p3eq:domain-disc-lemmas}. Moreover, the disk radius satisfies
	\(
	h_\alpha(r)\leq b_\alpha(r)-\ell,
	\)
	since $b_\alpha(r)-h_\alpha(r)$ is decreasing and
	\(
	b_\alpha(r_*)-h_\alpha(r_*)=\ell.
	\)
	Hence, the corresponding disks are contained in the exponential
	and cardioid targets for all $r\leq r_*$. The function
	$f_{\alpha,1/2}^{-}$  given in \eqref{p3eq:exthalfpm} attain the respective left boundary points
	at $r=r_*$, proving sharpness.
	
	In the nephroid case, $r_*=2/(11-6\alpha)\le1/3$ precisely when
	$\alpha\le5/6$.  The disk inclusion is applicable because
	$1\le b_\alpha(r)\le11/8<5/3$.  At $r=r_*$ its rightmost
	point is $5/3$; $f_{\alpha,1/2}^{+}$ establishes sharpness.
\end{proof}

\end{document}